\documentclass[12pt, a4paper]{amsart}

\usepackage[hmargin=30mm, vmargin=25mm, includefoot, twoside]{geometry}
\usepackage[bookmarksopen=true]{hyperref}
\usepackage[usenames,dvipsnames]{xcolor}

\usepackage{amscd}
\usepackage{amsfonts,amssymb,verbatim}
\usepackage{latexsym}
\usepackage{mathrsfs}
\usepackage{stmaryrd}
\usepackage{xspace}
\usepackage{enumerate, paralist}
\usepackage{graphicx}
\usepackage{subcaption}
\usepackage[all]{xy}
\usepackage{extarrows}
\usepackage{tikz-cd}
\usetikzlibrary{patterns.meta}

\usepackage{txfonts, pxfonts}

\usepackage{amsthm}
\usepackage{amsmath}

\usepackage{todonotes}
\newtheorem{thm}{Theorem}[section]
 \newtheorem{cor}[thm]{Corollary}
 \newtheorem{lem}[thm]{Lemma}
 \newtheorem{prop}[thm]{Proposition}

\numberwithin{equation}{section}

 \theoremstyle{definition}
  \newtheorem{defn}[thm]{Definition}

 \theoremstyle{remark}
 \newtheorem{rem}[thm]{Remark}
  \newtheorem{ex}[thm]{Example}

\newtheorem*{claim*}{Claim}

\def\emb{{\rm Emb}}
\def\imm{{\rm Imm}}
\def\Dax{{\rm Dax}}
\def\fq{{\rm FQ}}

\def\ZZ{\mathbb{Z}}

\begin{document}

\title[]{The Dax Invariant is Partially Stable \\ under External Stabilizations}

\author{Qizheng You and Zuyi Zhang}

\address[Q. You]{School of Mathematical Sciences, Peking University, China.}
\email{qizhengyou@stu.pku.edu.cn}

\address[Z. Zhang]{School of Mathematical Sciences, Peking University, China.}
\email{zhangzuyi1993@pku.edu.cn}

\date{}

\thanks{}

\begin{abstract}
  We show that, after one external stabilization, 
  the Dax invariant descends to the Freedman-Quinn invariant,
  while the Freedman-Quinn invariant is stable under external stabilizations.
  We also show that half-unknotted barbell diffeomorphisms become trivial after one external stabilization.
  Our main results yield two applications.
  First, the external stabilization distance for a pair of 
  homotopic (relative to the boundary) embedded disks takes values only in $\{0,1,\infty\}$.
  Second, the equivalences of certain pairs of homotopic embedded disks can not be
  compositions of half-unknotted barbell diffeomorphisms.
\end{abstract}

\date{\today}
\maketitle

\parskip 4pt

%\textit{Mathematics Subject Classification} (2020): .


\section{Introduction}\label{sec:intro}

The Dax invariant originates from the work of Dax \cite{D72} on the homotopy groups of embedding spaces.
In the further study \cite{G21} of the $4$-dimensional light bulb theorem,
Gabai used the Dax invariant to obstruct homotopic $2$-disks in $4$-manifolds from being isotopic.
Subsequently, Kosanovi\'c and Teichner in \cite{KT24} used the Dax invariant to give a
complete isotopy classification of embedded $2$-disks with fixed boundary and a boundary geometric dual.
Cha in \cite{C26}, Lin, Xie, and Zhang in \cite{LXZ26} extended the Dax invariant to the topological category.

Throughout this paper, we work in the smooth category.
For simplicity, we may omit the word ``smooth'' in the statements and proofs without the risk of confusion.
The following main result of this paper is to study the Dax invariant when taking external stabilizations 
(i.e., taking connected sums with $S^2 \times S^2$) on the ambient $4$-manifolds.

\begin{thm}\label{thm1}
  Let $X$ be a compact oriented $4$-manifold with nonempty boundary.
  We have the following commutative diagram.
  \begin{equation}\label{fig:thm1}
    \begin{tikzcd}
      \dfrac{\ZZ[\pi_1(X) \setminus \{1\}]^\sigma}{d_3(\pi_3(X))} \arrow[r, two heads, "q"]
      & \dfrac{\ZZ_2[T_X]}{\mu_3(\pi_3(X))}\\
      \pi_0\emb(D^2,X;D_0) \arrow[u, "\Dax"] \arrow[r, "j"] \arrow[ur, "\fq"]
      & \pi_0\emb(D^2,X \# (S^2 \times S^2);D_0) \arrow[u, "\Dax = \fq"]
    \end{tikzcd}
  \end{equation}
  Here are descriptions for the notions in the diagram.
  \begin{itemize}
    \item[(a)] The definitions of the domains and codomains are given in Definition \ref{defn:emb} and Definition \ref{defn:zp}.
    \item[(b)] The map $j$ is well-defined, given by regarding an embedded disk in $X$ as a disk in $X \# (S^2 \times S^2)$.
    \item[(c)] The maps $\Dax, \fq$ are the Dax invariants and Freedman-Quinn invariants on the corresponding $4$-manifolds, respectively.
    \item[(d)] Note that there is a natural projection $\tilde{q}: \ZZ[\pi_1(X) \setminus \{1\}]^\sigma \rightarrow \ZZ_2[T_X]$ 
    defined by $g+g^{-1} \mapsto 0$, and $t \mapsto t$ for $t \in T_X$.
    The projection map $\tilde{q}$ descends to the homomorphism $q$ on the quotients.
  \end{itemize}
\end{thm}

\begin{rem}
  Theorem \ref{thm1} can be briefly reformulated as follows.
  After one external stabilization, the Dax invariant descends to the Freedman-Quinn invariant,
  while the Freedman-Quinn invariant is stable under external stabilizations.
\end{rem}

\begin{rem}
  Regarding an embedded disk in $X$ as a disk in $X \# (S^2 \times S^2)$ does not yield a well-defined map
  between the embedding spaces $\emb(D^2,X;D_0)$ and $\emb(D^2,X \# (S^2 \times S^2);D_0)$.
\end{rem}

The barbell diffeomorphism introduced by Budney and Gabai in \cite{G19} is closely related to the study of isotopy in $4$-manifolds.
The standard barbell diffeomorphism is a self-diffeomorphism of $\mathcal{B} = (S^2 \times D^2) \natural (S^2 \times D^2)$, 
which is the identity near the boundary.
Given an embedding of $\mathcal{B}$ into a $4$-manifold, 
extending the standard barbell diffeomorphism by the identity gives a diffeomorphism of the ambient $4$-manifold.
The resulting diffeomorphism is called an \emph{implanted barbell diffeomorphism},
which is widely used in the study of the mapping class groups and the non-isotopic surfaces,
for example, in \cite{G19, LXZ25, LWXZ25}.

As reviewed in Definition \ref{defn:hubbl},
an implanted barbell diffeomorphism is called \emph{half-unknotted} if one of the two images of $S^2 \times D^2$ bounds a $3$-disk.
Our second result studies the triviality of half-unknotted barbell diffeomorphisms after one external stabilization.
The authors remark here that the origional idea of the proof of Theorem \ref{thm2} is obtained
after communications with Alison Tatsuoka and Xiayu Tan.

\begin{thm}\label{thm2}
  Let $X$ be a compact oriented $4$-manifold, possibly with boundary.
  Let $\beta$ be an implanted half-unknotted barbell diffeomorphism.
  If the connected sum $X \# (S^2 \times S^2)$ is taken away from the support of $\beta$,
  then $\beta$ is isotopic to ${\rm id}_{X \# (S^2 \times S^2)}$ relative to the boundary.
\end{thm}

External stabilization is used to eliminate obstructions to smooth isotopy for embedded surfaces. 
Auckly, Kim, Melvin, and Ruberman in \cite{AKMR15} constructed infinite families of topologically
isotopic but smoothly non-isotopic $2$-spheres which become smoothly isotopic after one external stabilization.
Subsequently, Auckly, Kim, Melvin, Ruberman, and Schwartz showed in \cite{AKMRS19} 
that two homologous closed oriented surfaces of the same genus 
become smoothly isotopic after one external stabilization,
under algebric assumptions on the complements and the homology classes of surfaces.
On the other hand, in \cite{LM21}, Lin and Mukherjee constructed a pair of topologically isotopic surfaces 
in a punctured $K3$ surface which remain smoothly non-isotopic after one external stabilization.

The next two theorems are the applications of Theorem \ref{thm1} and Theorem \ref{thm2}.

For a neatly embedded surface $\Sigma$ with boundary in a $4$-manifold $X$, 
a \emph{boundary geometric dual} is an embedded $2$-sphere $G$ in $\partial X$,
such that the normal bundle of $G$ is trivial, and $G$ intersects $\Sigma$ transversely at exactly one point.

Our first application shows that, for homotopic embedded disks with common boundary geometric dual,
if one external stabilization is not enough to eliminate the obstruction to isotopy,
any number of external stabilizations are still unable to eliminate it. 
A similar result is proved independently by Alex Navarro in his ongoing work.

\begin{thm}\label{thm:app1}
  Let $X$ be a compact connected oriented $4$-manifold with boundary.
  Let $D_0, D_1: D^2 \hookrightarrow X$ be two neat embeddings homotopic relative to the boundary.
  Suppose that $D_0,D_1$ admit a common boundary geometric dual.
  Then exactly one of the following three statements holds.
  \begin{itemize}
    \item[(1)] $D_0, D_1$ are isotopic relative to the boundary in $X$.
    \item[(2)] $D_0, D_1$ are not isotopic in $X$, but become isotopic relative to the boundary after one external stabilization on $X$.
    \item[(3)] For any positive integer $k$, 
    $D_0, D_1$ remain not isotopic after $k$ external stabilizations on $X$.
  \end{itemize} 
\end{thm}

Let $X$ be a compact connected oriented $4$-manifold with boundary 
and $D_0$ be a neat disk-embedding.
In \cite{KT24}, Kosanović and Teichner defined a geometric action $\phi$ 
of $\ZZ[\pi_1(X) \setminus \{1\}]^\sigma$ on $\emb_\partial(D^2,X;D_0)$.
As shown in Proposition \ref{prop:kt4},
it is deduced from their work that, for any $t$ in $\ZZ[\pi_1(X) \setminus \{1\}]^\sigma$, 
$D_0$ and $\phi(t,D_0)$ are \emph{equivalent as pairs}
(i.e., there is a self-diffeomorphism $\psi_t$ of $X$ relative to the boundary, taking $D_0$ to $\phi(t,D_0)$).
Our second application obstructs such self-diffeomorphism $\psi_t$ from being a composition of half-unknotted barbell maps,
for $t$ satisfying a certain condition.

\begin{thm}\label{thm:app2}
  Let $X$ be a compact connected oriented $4$-manifold with boundary, 
  and $D_0: D^2 \hookrightarrow X$ be a neat embedding,
  and $t$ be an element in $\ZZ[\pi_1(X)\setminus \{1\}]^\sigma$. 
  Suppose that $\tilde{q}(t) \notin \mu_3(\pi_3(X))$.
  Then the disk-embedding $\phi(t,D_0)$ is non-isotopic to $D_0$ relative to the boundary,
  and there is no composition of the half-unknotted barbell diffeomorphisms $\psi$ in $X$,
  such that $\psi \circ D_0 = \phi(t,D_0)$.
\end{thm}

\begin{rem}
  We assume that $D_0$ admits a boundary geometric dual.
  Compard with Theorem \ref{thm:app2}, 
  there is a half-unknotted barbell diffeomorphism $\beta$, 
  such that $\beta \circ D_0 = \phi(g+g^{-1},D_0)$,
  where $g$ is a nontrivial element in $\pi_1(X)$.
  In particular, the disk-embedding $\phi(2\tau,D_0)$ can be realized via the action of barbell diffeomorphism on $D_0$,
  for any $\tau$ in $T_X$.
\end{rem}

The paper is organized as follows.
In Section \ref{sec:daxbbl}, we review the definition of the Dax invariant and some related notions.
In Section \ref{sec:daxstb}, we clarify the notions related to Diagram (\ref{fig:thm1}) and prove Theorem \ref{thm1}.
In Section \ref{sec:bblstb}, we review properties of implanted barbell diffeomorphisms and prove Theorem \ref{thm2}.
In Section \ref{sec:app}, we restate Theorem \ref{thm:app1} in terms of the external stabilization distance, 
and prove Theorem \ref{thm:app1} and Theorem \ref{thm:app2}.

\subsection*{Acknowledgement} 
The authors would like to thank Professor Yi Xie for his continuous guidance and assistance throughout the entire research process. 
The authors would like to thank Alison Tatsuoka and Xiayu Tan for informative discussions on the proof of Theorem \ref{thm2}.
The authors would also like to thank Alex Navarro for communications on results relevant to Theorem \ref{thm:app1}.
The authors are partially supported by NSFC 12341105.

\subsection*{AI Declaration} 
AI is used only to check the grammer and offer guidance on creating figures and commutative diagrams using the TikZ package.

\section{Preliminary on the Dax invariant}\label{sec:daxbbl}

In this section, 
we first review the definitions and some basic properties of the Dax invariant, the Freedman-Quinn invariant and the barbell diffeomorphisms.
Throughout this section, we use $X$ to denote an oriented, compact, connected $4$-manifold with boundary.

\begin{defn}
  Let $Z$ be a manifold with boundary. 
  A smooth map $f:Z \rightarrow X$ is called \emph{neat},
  if it holds that $f^{-1}(\partial X) = \partial Z$, and $f$ is transverse to $\partial X$.
\end{defn}

\begin{defn}\label{defn:emb}
  Fix a neat embedding $D_0: D^2 \hookrightarrow \partial X$ of $2$-disk in $X$. 
  Then we define $\emb_\partial (D^2,X;D_0)$ to be the space 
  consisting of the neat embeddings $i:D^2 \hookrightarrow X$ 
  satisfying that $i|_{\partial D^2} = D_0|_{\partial D^2}$, and $i$ is homotopic to $D_0$ relative to the boundary.
  We equip the space $\emb_\partial (D^2,X;D_0)$ with $C^\infty$-topology.
\end{defn}

\begin{defn}\label{defn:zp}
  Denote the trivial element in $\pi_1(X)$ by $1$, 
  and the set consisting of the $2$-torsion elements in $\pi_1(X)$ by $T_X$.
  Let $\ZZ_2[T_X]$ be the $\ZZ_2$ linear space generated by $T_X$.
  Let $\ZZ[\pi_1 X \setminus \{1\}]$ be the free abelian group generated by the set $\pi_1(X) \setminus \{1\}$.
  There is an involution $\sigma$ on $\ZZ[\pi_1 X \setminus \{1\}]$ defnied by
  $$ \sigma \left( \sum_{g \in \pi_1(X), g \neq 1} n_g g \right) = \sum_{g \in \pi_1(X), g \neq 1} n_g g^{-1}. $$
  Then let $\ZZ[\pi_1 X \setminus \{1\}]^\sigma$ be the subgroup consisting of the elements fixed by $\sigma$.
  Note that $\ZZ[\pi_1 X \setminus \{1\}]^\sigma$ admits a basis $\{g+g^{-1} | g \neq 1, g \notin T_X\} \cup T_X$.
\end{defn}

The Dax invariant and the Freedman-Quinn invariant relative to the embedding $D_0$ can be describes as the following maps
\begin{equation}\label{eqn:daxfq}
  \begin{aligned}
    \Dax(-,D_0)&: \pi_0 \emb_\partial(D^2,X;D_0)
    \rightarrow
    \frac{\ZZ[\pi_1 X \setminus \{1\}]^\sigma}{d_3(\pi_3(X))}, \\
    \fq(-,D_0)&: \pi_0 \emb_\partial(D^2,X;D_0)
    \rightarrow
    \frac{\ZZ_2[T_X]}{\mu_3(\pi_3(X))}.
  \end{aligned}
\end{equation}
Here $d_3:\pi_3(X) \rightarrow \ZZ[\pi_1 X \setminus \{1\}]^\sigma$ and $\mu_3: \pi_3(X) \rightarrow \ZZ_2[T_X]$ 
are called the Dax homomorphism and the Wall's self-intersection homomorphism respectively. 
We give a brief review of them in the following subsection.

\subsection{The critical subset of the arc-embedding space}
We briefly review the definition of the arc-embedding space and the structure of the critical subset.

\begin{defn}
  Let $i_0: I \hookrightarrow X$ be a neat embedding of the interval $I = [0,1]$. 
  We define $\imm_\partial (I,X)$ to be the space consisting of the neat immersions $i: I \looparrowright X$,
  satisfying that $i|_{\partial I} = i_0|_{\partial I}$, and $\frac{{\rm d}i}{{\rm d} t}|_{\partial I} =  \frac{{\rm d}i_0}{{\rm d} t}|_{\partial I}$. 
\end{defn}

There is a generic subset $\emb_\partial (I,X)$ of $\imm_\partial (I,X)$, 
consisting of the neat embeddings in $\imm_\partial (I,X)$.
We denote the critical subset $\imm_\partial (I,X) \setminus \emb_\partial (I,X)$ by $\mathcal{C}_\partial(I,X)$.
Regarding the codimension of $\mathcal{C}_\partial (I,X)$ in $\emb_\partial (I,X)$, we review the following fact.

\begin{prop}\label{prop:crtsp}
  It holds the following.
  \begin{itemize}
    \item[(1)] There is no submanifold of $\mathcal{C}_\partial (I,X)$ with codimension $1$.
    \item[(2)] Let $\imm^{(1)}_\partial (I,X)$ be the submanifold consisting of neat immersions of $I$ in $X$ with only one transverse double point. 
    Then $\imm^{(1)}_\partial (I,X)$ is of codimension $2$. 
    The orientation of $X$, together with the standard orientation of $I$, induces a canonical coorientation of $\imm^{(1)}_\partial (I,X)$.
    \item[(3)] There is no submanifold of $\mathcal{C}_\partial (I,X) \setminus \imm^{(1)}_\partial (I,X)$ with codimension $2$. 
  \end{itemize}
\end{prop}

\subsection{The Dax homomorphism and the Wall's self-intersection homomorphism}\label{subsec:d3mu3}
We review the constructions and properties of the Dax homomorphism $d_3$ and the Wall's self-intersection homomorphism $\mu_3$.

We first review the construction of $d_3: \pi_3(X) \rightarrow \ZZ[\pi_1(X) \setminus \{1\}]^\sigma$.
Pick an element $\alpha$ in $\pi_3(X)$, represented by an immersion $f_\alpha: S^3 \looparrowright X$ mapping the two poles of $S^3$ to $i_0(0), i_0(1)$ respectively.
We regard $S^2$ as the equator of $S^3$.
Every point $x$ in $S^2$ determine a meridian arc $\gamma_x$ from the north pole to the south pole of $S^3$.
Therefore, the element $\alpha$ gives a map
$$ \phi_\alpha: S^2 \rightarrow \imm_\partial(I,X), \qquad x \mapsto f_\alpha \circ \gamma_x. $$
According to Proposition \ref{prop:crtsp} and an argument on genericity,
we may assume that $\phi_\alpha$ intersects $\imm^{(1)}_\partial (I,X)$ transversely at finitely many points.
Denote these points by $x_1,\cdots,x_n \in S^2$.
For $1 \leq i \leq n$, we assign a sign $\epsilon_x$ and an element $\sigma_x$ in $\pi_1(X)$.
We write the double point of $\phi_\alpha(x_i)$ as $\phi_\alpha(x_i)(t_i) = \phi_\alpha(x_i)(t_i')$,
where $t_i < t_i'$.
The sign $\epsilon_x \in \{1,-1\}$ is given by comparing the coorientation $ {\rm d}\phi_\alpha(-)(T_{x_i}S^2)$
with the origional coorientation of $\imm^{(1)}_\partial (I,X)$.
The element $\sigma_i$ in $\pi_1(X,i_0(0))$ is represented by the closed curve 
$\phi_\alpha(x_i)|_{[0,t_i']} * \overline{\phi_\alpha(x_i)|_{[0,t_i]}}$.
Here for curves $\gamma_1, \gamma_2$ in $X$,
$\gamma_1 * \gamma_2$ refers to the concatenation of $\gamma_1$ and $\gamma_2$,
and $\overline{\gamma_1}$ refers to the orientation-reversing curve of $\gamma_1$. 
Then the \emph{Dax homomorphism $d_3$} is given by
$$ d_3(\alpha) = \sum_{\sigma_i \ne 1} \epsilon_i \sigma_i. $$

There is a subgroup of $\ZZ[\pi_1(X) \setminus \{1\}]^\sigma$ 
generated by $\{g + g^{-1}: g \in \pi_1(X), g \neq 1 \}$.
There is a quotient homomorphism
$$ \tilde{q} : \ZZ[\pi_1(X) \setminus \{1\}]^\sigma \rightarrow \frac{\ZZ[\pi_1(X) \setminus \{1\}]^\sigma}{\left\langle g+g^{-1}\right\rangle } \cong \ZZ_2[T_X].$$
The following proposition of \cite{KT24} shows the definition and the properties of the \emph{Wall's self-intersection homomorphism $\mu_3$}.

\begin{prop}\cite[Theorem 3.16]{KT24}\label{prop:kt1}
  \begin{itemize}
    \item[(1)] It holds that $\tilde{q} \circ d_3 = \mu_3$.
    \item[(2)] Let $\tilde{X}$ be the universal covering of $X$. 
    The homomorphism $\mu_3$ can be factored as the composition $\tilde{\mu_3} \circ {\rm Hur}$ of 
    the Hurewicz map ${\rm Hur}: \pi_3(X) \cong \pi_3(\tilde{X}) \rightarrow H_3(\tilde{X})$
    and the homological self-intersection homomorphism $\tilde{\mu_3}: H_3(\tilde{X}) \rightarrow \ZZ_2[T_X].$
  \end{itemize}
\end{prop}

There is a direct corollary of Proposition \ref{prop:kt1} regarding the definition of the homomorphism $q$ in the diagram (\ref{fig:thm1}).

\begin{cor}\label{cor:q}
  The map $\tilde{q}$ descends to a surjective homomorphism $q$ in (\ref{fig:thm1}).
\end{cor}

\begin{proof}
  The homomorphism $q$ is well-defined due to Proposition \ref{prop:kt1} (1),
  and $q$ is surjective due to the surjectivity of $\tilde{q}$.
\end{proof}

\subsection{The Dax invariant and the Freedman-Quinn invariant}

We review the constructions of the Dax invariant and the Freedman-Quinn invariant in this subsection.
Let $D_1$ be an element in $\emb_\partial(D^2,X;D_0)$.
Pick a homotopy $ H: D^2 \times I \rightarrow X$
from $D_0$ to $D_1$ relative to the boundary.

We first review the construction of the Dax invariant.
We regard $D^2$ as the quotient space of $I \times I$ obtained by 
collapsing $I \times \{0\}$ and $I \times \{1\}$ to two distinct points respectively.
Denote by $a_t: I \rightarrow D^2$ the arc given by the image of $\{t\} \times I$ under the quotient map.
Therefore, the homotopy $H$ gives a two-parameter family of arc-embeddings
$$ \phi_H: I \times I \rightarrow {\rm Map}_\partial(I,X),
\qquad (s,t) \mapsto H(a_t(-),s). $$
Note that $\phi_H(s,t)$ is an embedding for $(s,t) \in \partial(I \times I)$.
By an argument on genericity, we may assume that $\phi_H$ maps into $\imm_\partial(I,X)$ 
and intersects $\imm^{(1)}_\partial(I,X)$ transversely at finitely many points.
Denote these points by $(s_1,t_1),\cdots,(s_n,t_n) \in I \times I$.
For $1 \leq i \leq n$, we assign a sign $\epsilon_i$ and an element $\sigma_i$ in $\pi_1(X)$ 
in the same way as in the construction of $d_3$ in Subsection \ref{subsec:d3mu3}.
Then we define
$$ \Dax(H) = \sum_{\sigma_i \neq 1} \epsilon_i \sigma_i
\in \ZZ[\pi_1(X) \setminus \{1\}]. $$
It is shown in \cite[Section 4]{KT24} that $\Dax(H)$ lies in the subgroup
$\ZZ[\pi_1(X) \setminus \{1\}]^\sigma$.
Then the \emph{Dax invariant} of $D_0$ and $D_1$ is defined by
$$ \Dax(D_0,D_1) = [\Dax(H)]
\in \frac{\ZZ[\pi_1(X) \setminus \{1\}]^\sigma}{d_3(\pi_3(X))}. $$
It is shown in \cite{G21} that the value of $\Dax(D_0,D_1)$ is independent on the choice of the homotopy $H$.

Recall that $q$ is the quotient map defined in Corollary \ref{cor:q}.
The following proposition of \cite{KT24} can be regarded as a definition of the \emph{Freedman-Quinn invariant}.

\begin{prop}\cite[Corollary 4.13]{KT24}\label{prop:kt2}
  Let $D_0,D_1: D^2 \hookrightarrow X$ be two neat embeddings which are homotopic relative to the boundary.
  Then it holds
  $$ q(\Dax(D_0,D_1)) = \fq(D_0,D_1). $$
\end{prop}

It is direct from the construction that both the Dax invariant and the Freedman-Quinn invariant
are invariant under isotopy of the disk-embeddings.
Therefore, as shown in (\ref{eqn:daxfq}), 
the domain of these two invariants can be regarded as $\pi_0 \emb_\partial(D^2,X;D_0)$.

\section{Proof of Theorem \ref{thm1}}\label{sec:daxstb}

In this section, we are devoted to the proof of Theorem \ref{thm1}.
We give an explicit construction of the map $j$ in the commutative diagram \ref{fig:thm1}.
Then we prove the commutativity of the diagram.
Throughout this section, we use $X$ to denote an oriented, compact, connected $4$-manifold with boundary,
and use $D_0$ to denote a neat disk-embedding in $X$.
 
\subsection{Construction of the map $j$}

Take a $4$-disk $B$ in the interior of $X$, disjoint from the image of $D_0$.
Take an orientation-reversing diffeomorphism $\psi: \partial B \rightarrow \partial B'$,
where $B'$ is an embedded $4$-disk in $S^2 \times S^2$.
We fix a model $ (X \setminus {\rm int}(B)) \cup_\psi ((S^2 \times S^2) \setminus {\rm int}(B'))$ for the external stabilization of $X$.

Let $\alpha$ be an element in $\pi_0\emb(D^2,X;D_0)$.
We may pick an embedding $D: D^2 \hookrightarrow X$ representing $\alpha$, 
such that the image of $D$ is disjoint from $B$ due to a transversality argument.
Therefore, we may regard $D$ as an embedding $D': D^2 \hookrightarrow X \# (S^2 \times S^2)$ 
via the natural inclusion $X \setminus {\rm int}(B) \subset X \# (S^2 \times S^2)$.
Then we define $j(\alpha)$ to be the element represented by $D'$ in $\pi_0\emb(D^2,X\# (S^2 \times S^2);D_0)$.

\begin{lem}
  The map $j$ is well-defined.
\end{lem}

\begin{proof}
  Suppose that $[D_1] = [D_2]$ in $\pi_0\emb(D^2,X;D_0)$,
  satisfying that they are disjoint from $B$.
  Take $H: D^2 \times I \rightarrow X$ to be the isotopy connecting $D_1$ and $D_2$.
  By the relative transversality argument, 
  we can modify $H$ to $G$ such that $G^{-1}(p) = \emptyset$ via a sufficiently small perturbation. 
  Here $b$ is the center of $B$.
  Since the perturbation is small, we may assume that the level-preserving lift
  $$\tilde{G}: D^2 \times I \rightarrow X \times I \qquad (x,t) \mapsto (G(x,t),t)$$ 
  is still an embedding, 
  which implies that $G$ is an isotopy. 
  Since the domain $D^2 \times I$ of $G$ is compact,
  after a radical expansion at $b$,
  we may further take $G$ to avoid $B$.
  
  The same arguement can show that the image of $[D]$ under $j$ is independent on the choice of $D':D^2 \hookrightarrow X \# (S^2 \times S^2)$,
  which concludes our proof.
\end{proof}

\subsection{The homomorphisms $d_3, \mu_3$ after one stabilization}

We denote $X \# (S^2 \times S^2)$ by $X^{\rm st}$ for simplicity. 
Let $\tilde{X}, \widetilde{X^{\rm st}}$ be the universal coverings of $X$ and $X^{\rm st}$ respectively.
Regarding the codomains of $d_3, \mu_3$, they are invariant after external stabilization.
That is because it holds the following isomorphisms
\begin{equation}\label{isopi1}
  \begin{tikzcd}
    \pi_1(X)& \pi_1(X \setminus B) \arrow[l,"(\text{inclusion})_*" '] \arrow[r,"(\text{inclusion})_*"]& \pi_1(X^{\rm st}) \arrow[ll,bend left=20,"(\text{collapse})_*"].
  \end{tikzcd}
\end{equation}

\begin{lem}\label{lem:h3}
  Under the identification (\ref{isopi1}),
  there is an isomorphism of $\ZZ[\pi_1(X)]$-modules $H_3(\tilde{X};\ZZ) \cong H_3(\widetilde{X^{\rm st}};\ZZ)$.
\end{lem}

\begin{proof}
Recall that $B,B'$ are the excluded $4$-balls respectively in $X$ and $S^2 \times S^2$, when constructing the connected sum.
Denote the lifts of $B$ to $\tilde{X}$ by $\{B_g\}_{g\in\pi_1(X)}$.
Let $Y = \tilde{X} \setminus \bigcup_{g\in\pi_1(X)}{\rm int}(B_g)$ and $N = (S^2 \times S^2) \setminus {\rm int}(B')$.
Then it hold the following decompositions
$$\tilde{X} = Y \cup_{\pi_1(X)} (\sqcup_{g\in\pi_1(X)} B_g), \quad
\widetilde{X^{\rm st}} = Y \cup_{\pi_1(X)} (\sqcup_{g\in\pi_1(X)} N_g),$$
where each $N_g$ is a copy of $N$.
We consider the Mayer-Vietoris sequences with respect to these two $\pi_1(X)$-equivariant decompositions.
Since $H_3(N)=H_3(D^4)=H_2(S^3)=0$, it holds that
$$
\begin{tikzcd}
\oplus_{\pi_1(X)}\ZZ \arrow[r,"i_*"] & H_3(Y) \arrow[r] & H_3(\widetilde X) \arrow[r] & 0 \\
\oplus_{\pi_1(X)}\ZZ \arrow[r,"i_*"] \arrow[u, equal] & H_3(Y) \arrow[r] \arrow[u, equal] 
& H_3(\widetilde{X^{\rm st}}) \arrow[r] \arrow[u, dashed, "\cong"] & 0,
\end{tikzcd}
$$
where $i:\sqcup_{g\in\pi_1(X)}\partial B_g \hookrightarrow Y$ is the natural inclusion.
Due to the five lemma, we have the isomorphism $H_3(\tilde{X}) \cong H_3(\widetilde{X}^{\rm st})$ of $\ZZ[\pi_1(X)]$-modules.
\end{proof}

We denote the Wall's intersection form for $X^{\rm st}$ by $\mu_3^{\rm st}$.
The following corollary is directly due to Lemma \ref{lem:h3} and Proposition \ref{prop:kt1} (2).

\begin{cor}\label{cor:mu3st}
  The isomorphism (\ref{isopi1}) gives $T_X \cong T_{X^{\rm st}}$.
  Under such identification, it holds that ${\rm Im}(\mu_3) = {\rm Im}(\mu_3^{\rm st})$.
\end{cor}

\begin{proof}
  We have the following diagram. The commutativity and surjectivity will be shown later.
  \begin{equation}\label{fig2}
  \begin{tikzcd}
    \pi_3(X) \arrow[r,two heads,"{\rm Hur}"] \arrow[rr,bend left=20,"\mu_3"] & H_3(\tilde{X}) \arrow[r,"\tilde{\mu_3}"] & \ZZ_2[T_X] \\
    \pi_3(X^{\rm st}) \arrow[r,two heads,"{\rm Hur}"] \arrow[rr,bend right=20,"\mu_3^{\rm st}"'] & H_3(\widetilde{X^{\rm st}}) \arrow[r,"\widetilde{\mu_3^{\rm st}}"] \arrow[u, "\cong"] 
    & \ZZ_2[T_{X^{\rm st}}] \arrow[u, "\cong"].
  \end{tikzcd}
  \end{equation}

  Note that the two vertical arrows can be regarded to be induced by the collapse map.
  Therefore, the right block of the diagram (\ref{fig2}) commutes.

  Since $X$ has nonempty boundary, 
  the Whitehead's exact sequence of $\tilde{X}$ gives the following short exact sequence
  $$
  \begin{tikzcd}
    0 \arrow[r] & \Gamma(\pi_2(X)) \arrow[r] 
    & \pi_3(X) \arrow[r,"{\rm Hur}"] & H_3(\tilde{X}) \arrow[r] & 0.
  \end{tikzcd}
  $$
  Apply the same arguement for $\widetilde{X^{\rm st}}$,
  we obtain that the two Hurewicz maps in diagram (\ref{fig2}) are surjective.
  It concludes our proof.
\end{proof}

We denote the Dax homomorphism for $X^{\rm st}$ by $d_3^{\rm st}$.
In the following lemma, we compute the image of $d_3^{\rm st}$.

\begin{lem}\label{lem:imd3st}
  Under the identification (\ref{isopi1}),
  $d_3^{\rm st}(\pi_3(X^{\rm st}))$ is generated by the union of
  $\{g+g^{-1} | g \in \pi_1(X^{\rm st}), g \ne 1\}$ and $d_3(\pi_3(X))$.
\end{lem}

\begin{proof}
  Because the pair $(X,X \setminus B)$ is $3$-connected,
  the homomorphism $\pi_3(X \setminus B) \rightarrow \pi_3(X)$ induced by the inclusion is surjective.
  Note that the inclusion $X \setminus B \rightarrow X$ can be factored to be the composition
  of the inclusion $X \setminus B \rightarrow X^{\rm st}$ and the collapse map $X^{\rm st} \rightarrow X$.
  Therefore, the homomorphism $\pi_3(X^{\rm st}) \rightarrow \pi_3(X)$ induced by the collapse map is surjective.
  According to the naturality of the Dax homomorphism, the following commutative diagram
  $$
  \begin{tikzcd}
    \pi_3(X) \arrow[r,"d_3"] & \ZZ[\pi_1(X) \setminus \{1\}]^\sigma \\
    \pi_3(X^{\rm st}) \arrow[r,"d_3^{\rm st}"] \arrow[u,two heads,"(\text{collapse})_*"] &\ZZ[\pi_1(X^{\rm st}) \setminus \{1\}]^\sigma \arrow[u,equal]
  \end{tikzcd}
  $$
  deduces that $d_3(\pi_3(X)) \subset d_3^{\rm st}(\pi_3(X^{\rm st}))$.

  There are two embedded $2$-spheres $S_0 = \{{\rm pt}\} \times S^2, S_1 = S^2 \times \{{\rm pt}\}$ in $S^2 \times S^2$.
  They can be regarded to be embedded in $X^{\rm st}$, and represent two elements in $\pi_2(X^{\rm st})$.
  Without causing ambiguity, we denote these elements still by $S_0, S_1$.
  Pick $g \in \pi_1(X^{\rm st})$, consider the Whitehead product $[g \cdot S_0, S_1]$ in $\pi_3(X^{\rm st})$,
  where the dot refers to the action of fundamental group on homotopy groups.
  According to \cite[Proposition 3.14]{KT24}, we have
  $$ d_3^{\rm st}[g \cdot S_0, S_1] = \lambda(g \cdot S_0, S_1) + \lambda(S_1, g \cdot S_0) = g + g^{-1}.$$
  Here $\lambda: \pi_2(X^{\rm st}) \times \pi_2(X^{\rm st}) \rightarrow \ZZ[\pi_1(X^{\rm st})]$ is the equivariant intersection form.
  Therefore, for any $g \in \pi_1(X^{\rm st})$, it holds $g + g^{-1} \in d_3^{\rm st}(\pi_3(X^{\rm st}))$.

  Recall that $ \tilde{q}$ is the projection from $\ZZ[\pi_1(X) \setminus \{1\}]^\sigma$ to $\ZZ_2[T_X]$.
  Due to Proposition \ref{prop:kt1} (1) and Corollary \ref{cor:mu3st}, we have
  $$ \tilde{q} \circ d_3 (\pi_3(X)) = \mu_3 (\pi_3(X)) = \mu_3^{\rm st} (\pi_3(X^{\rm st})) = \tilde{q} \circ d_3^{\rm st}(\pi_3(X^{\rm st})).$$
  It deduces that $d_3^{\rm st} (\pi_3(X^{\rm st})) \subseteq \langle \ker \tilde{q} \cup d_3 (\pi_3(X)) \rangle$,
  which concludes our proof.
\end{proof}

\subsection{Commutativity of the diagram}

In this subsection, we prove the following proposition and thereby complete the proof of Theorem \ref{thm1}.

\begin{prop}
  The diagram (\ref{fig:thm1}) commutes.
\end{prop}

\begin{proof}
  The upper triangle commutes, because of Proposition \ref{prop:kt1} (1) and the definitions of the Dax invariant and the Freedman-Quinn invariant.

  For $X^{\rm st}$, the Dax invariant and the Freedman-Quinn invariant are identical, 
  because of Lemma \ref{lem:imd3st} and the definition of these invariants. 

  Consider the lower triangle.
  Let $D_1, D_2$ be two elements in $\emb (D^2,X;D_0)$, such that they are disjoint with the excluded ball $B$.
  Take $H: D^2 \times I \rightarrow X$ to be the homotopy connecting $D_1$ and $D_2$. 
  Via a relative transversality argument, we may assume that $H$ is self-transverse and disjoint with $B$.
  Therefore, $H$ can be regarded as an homotopy in $X^{\rm st}$ connecting embeddings representing $j[D_1]$ and $j[D_2]$.
  According to the definition of the Freedman-Quinn invariant,
  the elements in $\ZZ_2[T_X]$ induced by $H$ in $X$ and $X^{\rm st}$ are identical under the identification (\ref{isopi1}).
  Therefore, the lower triganle commutes.
\end{proof}

\section{Proof of Theorem \ref{thm2}}\label{sec:bblstb}

The goal of this section is to prove Theorem \ref{thm2}.
We first reveiew the constructions and properties of implanted barbell diffeomorphisms.

\subsection{Implanted barbell diffeomorphisms}

In this subsection, we review the notions of the implanted barbell diffeomorphisms introduced in \cite{G19}.

Let $\mathcal{B} = (S^2 \times D^2) \natural (S^2 \times D^2)$, namely, 
the boundary connected sum of two copies of $S^2 \times D^2$. 
We call $\mathcal{B}$ the \emph{standard barbell}.
The two copies of $S^2 \times D^2$ are called the \emph{cuffs} of the standard barbell.
Let $0$ be the center of $D^2$.
Then the $2$-sphere $S^2 \times \{0\}$ in every cuff is called the \emph{core} of the corresponding cuff.
The arc in $\mathcal{B}$ connecting the two cores of the cuffs is called the \emph{bar} of the standard barbell.

The \emph{standard barbell diffeomorphism} $\beta$ is a self-diffeomorphism of $\mathcal{B}$ that fixing a neighbourhood of its boundary.
For the precise construction of $\beta$, we refer the readers to \cite[Construction 5.3]{G19}.
Let $X$ be a 4-manifolds. 
Given an embedding $\iota:\mathcal{B} \hookrightarrow X$,
we can define the \emph{implanted barbell diffeomorphism} $\beta_\iota$ on $X$,
via extending $\iota \circ \beta \circ \iota^{-1}: \iota(\mathcal{B}) \rightarrow \iota(\mathcal{B})$ by the identity map.

\begin{defn}\label{defn:hubbl}
  An implanted barbell diffeomorphism $\beta_\iota$ is called \emph{half-unknotted},
  if there is a core $\iota(S)$ of the implanted barbell $\iota(\mathcal{B})$,
  such that $\iota(S)$ is unknotted in $X$.
  namely, the embedded $2$-sphere $\iota(S)$ bounds an embedded $3$-disk in $X$.
\end{defn}

\begin{ex}\label{ex:srbbl}
  We review the self-referential barbell diffeomorphisms constructed in \cite[Subsubsection 4.3.1]{LWXZ25}.
  Let $X$ be a compact oriented $4$-manifold with boundary, 
  and $D: D^2 \hookrightarrow X$ be a neat embedding with a boundary geometric dual $G \subset \partial X$. 
  Pick an element $g$ in $\pi_1(X)$. 
  We construct a path $\gamma_0: I \rightarrow X$ satisfying the following conditions.
  \begin{itemize}
    \item[(1)] The starting point $\gamma_0(0)$ lies in $G \setminus D(D^2)$.
    \item[(2)] It holds that $\gamma^{-1}(\partial X) = \{0\}, \gamma^{-1}(D(D^2)) = \emptyset$.
    \item[(3)] It exists $t_0 \in (0,1)$, such that the only double point of $\gamma_0$ is $\gamma_0(t_0) = \gamma_0(1)$.
    \item[(4)] The concatenation loop $\gamma * \overline{\gamma|_{[0,t_0]}}$ represents $g$ in $\pi_1(X)$.
    Here the bar means the orientation-reversing path, and the star means the concatenation of path.
  \end{itemize} 
  Let $S$ be the meridian of $\gamma_0$ at $t = t_0$.
  We shrink $\gamma_0$ at its endpoint $\gamma_0(1)$ to obtain an embedding $\gamma: I \hookrightarrow X$ 
  satisfying $\gamma(0) \in G$, $\gamma(1) \in S$.
  Since $G$ and $S$ both admit self-intersection number $0$,
  there is a small neighbourhood $N$ of $G \cup \gamma \cup S$ diffeomorphic to $\mathcal{B}$.  
  Let $\iota: \mathcal{B} \rightarrow X$ be the embedding satisfying $\iota(\mathcal{B}) = N$.
  Then we call the implantation $\beta_\iota$ a \emph{self-referential barbell diffeomorphism}. 
  Note that the meridian sphere $S$ is a core of $\beta_\iota$, who is unknotted in $X$.
  Therefore, any self-referential barbell diffeomorphism is half-unknotted.
\end{ex}

Considering the action of self-referential barbell diffeomorphisms on embedded disks,
we have the following proposition.
The proposition is a direct corollary of \cite[Construction 5.3]{G19}.
For the definition of self-referential tubes, we refer the readers to \cite[Definition 2.1]{G21}.

\begin{prop}
  We use the notation in Example \ref{ex:srbbl}.
  The disk-embedding $\beta_\iota \circ D$ can also be obtained by attaching a self-referential tube on $D$ along $g$.
\end{prop}

\subsection{Several properties of barbell diffeomorphisms}

In this subsection, we review some basic properties of barbell diffeomorphisms.
The following two propositions show the isotopy invariance and the triviality of barbell diffeomorphisms.

\begin{prop}\label{prop:isobbl}
  If two implantations $\iota, \iota'$ are isotopic,
  the implanted barbell diffeomorphisms are isotopic.
\end{prop}

\begin{proof}
  The proof is direct via the construction.
\end{proof}

\begin{prop}
  Consider an implanted barbell diffeomorphism $\beta_\iota$.
  Let $S$ be a core of the standard barbell $\mathcal{B}$.
  Suppose that $\iota(S)$ bounds a $3$-disk in $X$, which is disjoint from the bar and the other core of $\iota(\mathcal{B})$.
  Then $\beta_\iota$ is isotopic to ${\rm id}_X$ in $X$.
\end{prop}

\begin{proof}
  The barbell implantation $\iota$ extends to an
  embedding of the grasper obtained by filling in the cuff $S$.
  The result then follows from \cite[Lemma 7, Lemma9]{FGHK24}.
\end{proof}

Considering the composition of barbell diffeomorphisms, 
we have the following connected sum formula in \cite{LWXZ25}.

\begin{prop}\cite[Proposition 2.8]{LWXZ25}\label{prop:csf}
  Let $X$ be a compact oriented $4$-manifold, possibly with boundary.
  Let $S_0, S_1, S_2$ be disjoint embedded $2$-spheres in $X$ with self-intersection number $0$,
  and $\gamma_{01}, \gamma_{12}: I \hookrightarrow X$ be two disjoint embedded paths satisfying the following.
  \begin{itemize}
    \item[(1)] The endpoints of the paths lie in the embedded spheres.
    Namely, we have $\gamma_{01}(0) \in S_0, \gamma_{01}(1), \gamma_{12}(0) \in S_1$, and $\gamma_{12}(1) \in S_2$.
    \item[(2)] The interior of every path is disjoint from the union of $S_0,S_1,S_2$. 
  \end{itemize}
  We denote the embedded sphere $S_1 \#_{\gamma_{12}} S_2$ by $S_{12}$.
  Pick a path $\eta: I \hookrightarrow S_1$ connecting $\gamma_{01}(1)$ and $\gamma_{12}(0)$.
  We denote concatenation $\gamma_{01} * \eta * \gamma_{12}$ after smoothing corners by $\gamma_{02}$.
  Fix three implantations 
  $$ \iota_{01}: \mathcal{B} \hookrightarrow \nu(S_0 \cup \gamma_{01} \cup S_1),
  \iota_{02}: \mathcal{B} \hookrightarrow \nu(S_0 \cup \gamma_{02} \cup S_2),
  \ \text{and} \ \iota_{012}: \mathcal{B} \hookrightarrow \nu(S_0 \cup \gamma_{01} \cup S_{12}).$$
  Then $\beta_{\iota_{012}}$ is isotopic to $\beta_{\iota_{02}} \circ \beta_{\iota_{01}}$ in $X$ relative to the boundary.
\end{prop}

\subsection{Half-unknotted barbell maps after one stabilization}
This subsection is devoted to offer a proof of Theorem \ref{thm2}.

We use the notation given when stating Theorem \ref{thm2}.
Recall that $X$ is a compact oriented $4$-manifold, possibly with boundary,
and $\beta_\iota$ be an implanted half-unknotted barbell diffeomorphism.
When constructing the external stabilization $X \# (S^2 \times S^2)$ of $X$, 
it is required that the excluded $4$-disk $B$ in $X$ is disjoint with $\partial X \cup \iota(\mathcal{B})$.
We denote the cores and the bar of $\iota(\mathcal{B})$ by $S_0, S_1$ and $\gamma_{01}$ respectively.
We may suppose that $S_1$ is the unknotted cuff, and use $D$ to denote the $3$-disk bounded by $S_1$.

Take $S_2$ to be a vertical $2$-sphere in $S^2 \times S^2$, 
disjoint from the excluded $4$-disk $B'$ when constructing the connected sum. 
Thus $S_2$ is an embedded $2$-sphere in $X \# (S^2 \times S^2)$.
Take $\gamma_{12}$ be an embedded arc connecting $S_1$ and $S_2$,
with $\gamma_{12}^{-1}(D) = \{0\}, \gamma_{12}^{-1}(S_2) = \{1\}$, 
and disjoint from the neighbourhood of $S_0$ and $\gamma_{01}$ in $\iota(\mathcal{B})$.
Pick a path $\eta: I \hookrightarrow S_1$ connecting $\gamma_{01}(1)$ and $\gamma_{12}(0)$.

The above constructions are illustrated in Figure \ref{fig1}.
Note that we depict $S_1$ as a circle with a marked point to indicate that the circle is suspended along the time coordinate.  
And the grey shaded disk refers to $D$ bounded by $S_1$.

\begin{figure}[htbp]
  \centering
  \begin{tikzpicture}[
    scale=0.9,
    transform shape,
    x=7.8mm,y=7.8mm,
    line width=.78pt,line cap=round,line join=round,
    every node/.style={font=\small,inner sep=1pt},
    ballmark/.style={draw,pattern={Lines[angle=66,distance=3pt,line width=.65pt]}}
  ]

  % S_0
  \begin{scope}[shift={(1.82,2.36)}]
    \draw (0,0) circle[radius=.83];
    \begin{scope}[rotate=20]
      \draw (0,.83) arc[start angle=90,end angle=270,
                         x radius=.19,y radius=.83];
      \draw[dash pattern=on 4pt off 3pt]
        (0,.83) arc[start angle=90,end angle=-90,
                    x radius=.19,y radius=.83];
    \end{scope}
    \node at (-.40,-1.33) {$S_0$};
    \node at (3,-1) {$X$};
  \end{scope}

  % S_1
  \begin{scope}[shift={(5.28,5.02)}]
  \fill[gray,opacity=.15]
  (0,0) circle[radius=.98];
    \draw (-112:.98) arc[start angle=-112,end angle=229,radius=.98];
    \fill (67:.98) circle[radius=.09];
    \node at (1.37,-.20) {$S_1$};
    \draw (205:.98)
      .. controls (-1.17,-.79) and (-1.59,-.88) .. (-1.74,-.60)
      .. controls (-1.92,-.26) and (-1.37,.32) .. (-1.1,.2);
    \node at (-1,-2) {$\gamma_{01}$};
  \end{scope}

  % Connecting arc
  \draw (2.539,2.775)
    .. controls (3.34,3.18) and (4.25,3.24) .. (4.67,4.01)
    .. controls (4.95,4.52) and (4.85,4.91) .. (4.47,5.13);

  % B
  \path[ballmark] (6.27,3.24) circle[radius=.43];
  \node at (6.27,2.43) {$B$};

  % Red arc from S_1 to B
  \draw[red] (5.28,5.02) ++(-67:.98)
    .. controls (5.73,3.92) and (5.99,3.79)
    .. (6.1159,3.6414);

  % Union
  \node at (9.99,3.04) {$\displaystyle\bigcup_{\partial D^4}$};

  % Right-hand side
  \begin{scope}[shift={(15.82,3.25)}]
    \draw (-3.23,0) -- (-.56,0) (.56,0) -- (3.23,0);
    \draw (0,-3.20) -- (0,-.56) (0,.56) -- (0,3.72);

    \path[ballmark] (0,0) circle[radius=.56];
    \node at (-.76,-.80) {$B'$};

    \node at (1.2,3.45) {vertical $S^2$};
    \node at (3.3,-.3) {horizontal $S^2$};

    % S_2 and eta
    \begin{scope}[red]
      \draw (-1.45,3.72) -- (-1.45,-3.20);
      \node at (-1.75,3.45) {$S_2$};
      \draw (-1.45,1.10) -- (148:.56);
      \node at (-.55,.8) {$\gamma_{12}$};
    \end{scope}
  \end{scope}

  \end{tikzpicture}
  \caption{}
  \label{fig1}
\end{figure}

\begin{figure}[htbp]
\centering
\begin{tikzpicture}[
  scale=0.9,
  transform shape,
  x=7.8mm,y=7.8mm,
  line width=.78pt,line cap=round,line join=round,
  every node/.style={font=\small,inner sep=1pt},
  ballmark/.style={draw,pattern={Lines[angle=66,distance=3pt,line width=.65pt]}}
]
% S_0: the back half of the meridian is dashed.
\begin{scope}[shift={(1.82,2.36)}]
  \draw (0,0) circle[radius=.83];
  \begin{scope}[rotate=20]
    \draw (0,.83) arc[start angle=90,end angle=270,
                      x radius=.19,y radius=.83];
    \draw[dash pattern=on 4pt off 3pt]
      (0,.83) arc[start angle=90,end angle=-90,
                  x radius=.19,y radius=.83];
  \end{scope}
  \node at (-.40,-1.33) {$S_0$};
  \node at (3,-1) {$X$};
\end{scope}

% S_1: leave a small gap where the joining curve passes in front.
\begin{scope}[shift={(5.28,5.02)}]
  % Gray shading inside S_1
  \fill[gray,opacity=.15]
  (0,0) circle[radius=.98];
  % Cut out the arc between the two tube walls.
  \draw (-112:.98) arc[start angle=-112,end angle=-73,radius=.98];
  \coordinate (neckA) at (-73:.98);
  \coordinate (neckB) at (-61:.98);
  \draw (neckB) arc[start angle=-61,end angle=229,radius=.98];
  \fill (67:.98) circle[radius=.09];
  \node[anchor=west] at (1.10,-.20) {$S_1\#_{\gamma_{12}} S_2$};
  \draw (205:.98)
    .. controls (-1.17,-.79) and (-1.59,-.88) .. (-1.74,-.60)
    .. controls (-1.92,-.26) and (-1.37,.32) .. (-1.1,.2);
  \node at (-1,-2) {$\gamma_{01}$};
\end{scope}
\draw (2.539,2.775)
  .. controls (3.34,3.18) and (4.25,3.24) .. (4.67,4.01)
  .. controls (4.95,4.52) and (4.85,4.91) .. (4.47,5.13);

\path[ballmark] (6.27,3.24) circle[radius=.43];
\node at (6.27,2.43) {$B$};

% Tube walls terminate exactly on the boundary of B.
\begin{scope}[shift={(6.27,3.24)},red]
  % Red shading inside the tube
  \fill[red,opacity=.20]
  (neckA)
  .. controls +(-65:.19) and +(128:.18)
  .. (125:.43)
  arc[start angle=125,end angle=97,radius=.43]
  .. controls +(128:.18) and +(-65:.19)
  .. (neckB)
  -- cycle;
  \draw (neckA) .. controls +( -65:.19) and +(128:.18) .. (125:.43);
  \draw (neckB) .. controls +( -65:.19) and +(128:.18) .. (97:.43);
\end{scope}

% Gluing along the boundary of the four-dimensional disk.
\node at (9.99,3.04) {$\displaystyle\bigcup_{\partial D^4}$};

% The two copies of S^2 meet inside B'.
\begin{scope}[shift={(15.82,3.25)}]
  \draw (-3.23,0) -- (-.56,0) ( .56,0) -- (3.23,0);
  \draw (0,-3.20) -- (0,-.56) (0,.56) -- (0,3.72);
  \path[ballmark] (0,0) circle[radius=.56];
  \node at (-.76,-.80) {$B'$};
  \node at (1.2,3.45) {vertical $S^2$};
  \node at (3.3,-.3) {horizontal $S^2$};

  % Red additions inherit the line width and node font.
  \begin{scope}[red]
    % Two parallel lines at distance 0.102 from the axis of the tube.
    \pgfmathsetmacro{\gapY}{.102/cos(37)}
    \pgfmathsetmacro{\midY}{1.45*tan(37)}
    \pgfmathsetmacro{\turn}{asin(.102/.56)}
    % Red shading inside the tube
    \fill[red,opacity=.20]
    (-1.45,{\midY+\gapY})
    -- ({143-\turn}:.56)
    arc[start angle={143-\turn},
        end angle={143+\turn},
        radius=.56]
    -- (-1.45,{\midY-\gapY})
    -- cycle;
    \draw (-1.45,3.72) -- (-1.45,{\midY+\gapY}) -- ({143-\turn}:.56);
    \draw (-1.45,-3.20) -- (-1.45,{\midY-\gapY}) -- ({143+\turn}:.56);
    \node[anchor=east] at (-1.62,3.45) {$S_1\#_{\gamma_{12}} S_2$};
  \end{scope}
\end{scope}
\end{tikzpicture}
\caption{}
\label{fig2}
\end{figure}

We denote the embedded sphere $S_1 \#_{\gamma_{12}} S_2$ by $S_{12}$,
and the concatenation $\gamma_{01} * \eta * \gamma_{12}$ after smoothing corners by $\gamma_{02}$.
These constructions are illustrated in Figure \ref{fig2}.
Now we have three implantations of the standard barbell
$$ \iota: \mathcal{B} \hookrightarrow \nu(S_0 \cup \gamma_{01} \cup S_1),
  \iota_{02}: \mathcal{B} \hookrightarrow \nu(S_0 \cup \gamma_{02} \cup S_2),
  \ \text{and} \ \iota_{012}: \mathcal{B} \hookrightarrow \nu(S_0 \cup \gamma_{01} \cup S_{12}).$$
Apply Proposition \ref{prop:csf}, we obtain that $\beta_{\iota_{02}}\circ\beta_{\iota}$
is isotopic to $\beta_{\iota_{012}}$ relative to the boundary.
We show the triviality of $\beta_\iota$ in $X \# (S^2 \times S^2)$ via the following lemma.

\begin{lem}
  The diffeomorphisms $\beta_{\iota_{02}}$ and $\beta_{\iota_{012}}$ are isotopic relative to the boundary.
\end{lem}

\begin{proof}
  We prove this lemma by constructing the isotopy from $\beta_{\iota_{012}}$ to $\beta_{\iota_{02}}$.
  Note that it is sufficient to construct the isotopy between their corresponding implanted barbells,
  according to Proposition \ref{prop:isobbl}.

  The tube with guiding arc $\gamma_{12}$ bounds a $3$-disk $D'$,
  which is shown by the red shaded solid tube in Figure \ref{fig2}.
  To be specific, we may identify $D'$ to $I \times D^2$.
  Here $I \times \{0\}$ is the guiding arc $\gamma_{12}$,
  and $\{0\} \times D^2, \{1\} \times D^2$ are the bases of the tube on $S_1$ and $S_2$ respectively.

  Note that $D \cup D'$ is still a $3$-disk.
  Hence there is an ambient isotopy supported in a small neighbourhood of $D \cup D'$,
  sending all the intersection points of $D$ and $\gamma_{01}$ 
  to a small neighbourhood $[1-\varepsilon,1] \times D^2$ of the end base $\{1\} \times D^2$ of the solid tube $D'$.
  Here $\varepsilon$ is a positive number, which is sufficiently small.

  Then we apply a further ambient isotopy.
  This ambient isotopy is extented from the isotopy given by pushing the interior of $[1-\varepsilon,1] \times D^2$
  in the direction of increasing first coordinate, such that it is pushed out of $D'$.
  The result of this ambient isotopy is shown in Figure \ref{fig3}.
  The implanted barbell after isotopy still admits the core $S_0$ and $S_{12}$ of two cuffs,
  while we denote its bar by $\tilde{\gamma}$.

  Note that $D \cup D'$ is disjoint from $\tilde{\gamma}$.
  Thus, there is an ambient isotopy sending $S_{12}$ to $S_2$ by shrinking the disk $D \cup D'$.
  The resulting implanted barbell admits the core $S_0$ and $S_2$, and the bar $\tilde{\gamma} * \eta * \gamma_{12}$.

  It remains to show that there is an isotopy $\{i_t\}_{t \in [0,1]}$ relative to the endpoints, 
  satisfying $i_0 = \gamma_{01} * \eta * \gamma_{12}$, $i_1 = \tilde{\gamma} * \eta * \gamma_{12}$,
  and $i_t((0,1)) \cap (S_0 \cup S_2) = \emptyset$ for any $t \in [0,1]$. 
  Pick $S'_0, S'_2$ to be parallel copies of $S_0,S_2$ respectively.
  Since a homotopy of curve in a $4$-manifold can be perturbed to an isotopy,
  it is sufficient to show that $\tilde{\gamma} * \overline{\gamma_{01}}$ represent 
  the trivial element in $\pi_1(X \# (S^2 \times S^2) \setminus (S'_0 \cup S'_2); \gamma_{01}(0) )$.
  There is a smooth map $c: X \# (S^2 \times S^2) \setminus (S'_0 \cup S'_2) \rightarrow X \setminus S'_0$
  given by collapse a small neighbourhood of $D \cup D' \cup (S^2 \times S^2 \setminus S'_2)$.
  The induced map $c_*$ between fundamental groups is an isomorphism.
  The loop $c \circ (\tilde{\gamma} * \overline{\gamma_{01}})$ is identical to $c \circ (\gamma_{01} * \overline{\gamma_{01}})$, 
  up to a reparametrization.
  That is because the different part of $\tilde{\gamma}$ and $\gamma_{01}$ lies in a small neighbourhood of $D \cup D'$.
  Therefore, we have
  $$c_*[\tilde{\gamma} * \overline{\gamma_{01}}] = c_* [\gamma_{01} * \overline{\gamma_{01}}] = c_*(0) = 0 \in \pi_1(X \setminus S'_0).$$
  It deduces that $\tilde{\gamma} * \overline{\gamma_{01}}$ represents the trivial element, 
  which concludes our proof.
\end{proof}

\begin{figure}[htbp]
\centering
\begin{tikzpicture}[
  scale=.9,transform shape,
  hiddenarc/.style={dash pattern=on 1.8pt off 1.7pt},
  x=7.8mm,y=7.8mm,
  line width=.78pt,line cap=round,line join=round,
  every node/.style={font=\small,inner sep=1pt},
  ballmark/.style={draw,pattern={Lines[angle=66,distance=3pt,line width=.65pt]}}
]
% S_0: the back half of the meridian is dashed.
\begin{scope}[shift={(1.82,2.36)}]
  \draw (0,0) circle[radius=.83];
  \begin{scope}[rotate=20]
    \draw (0,.83) arc[start angle=90,end angle=270,
                      x radius=.19,y radius=.83];
    \draw[dash pattern=on 4pt off 3pt]
      (0,.83) arc[start angle=90,end angle=-90,
                  x radius=.19,y radius=.83];
  \end{scope}
  \node at (3,-1) {$X$};
  \node at (-.40,-1.33) {$S_0$};
\end{scope}

% S_1: leave a small gap where the joining curve passes in front.
\begin{scope}[shift={(5.28,5.02)}]
  \fill[gray,opacity=.15] (0,0) circle[radius=.98];
  % Cut out the arc between the two tube walls.
  \draw (-112:.98) arc[start angle=-112,end angle=-73,radius=.98];
  \coordinate (neckA) at (-73:.98);
  \coordinate (neckB) at (-61:.98);
  \draw (neckB) arc[start angle=-61,end angle=229,radius=.98];
  \fill (67:.98) circle[radius=.09];
  \node[anchor=west] at (1.10,-.20) {$S_1\#_{\gamma_{12}} S_2$};
  \draw (205:.98)
    .. controls (-1.17,-.79) and (-1.59,-.88) .. (-1.74,-.60)
    .. controls (-1.92,-.26) and (-1.36,.24) .. (-1.08,.24);
  \node at (-1,-2) {$\tilde{\gamma}$};
\end{scope}
\path[ballmark] (6.27,3.24) circle[radius=.43];
\node at (6.27,2.43) {$B$};

% Tube walls terminate exactly on the boundary of B.
\begin{scope}[shift={(6.27,3.24)},red]
  \fill[red,opacity=.20] (neckA)
    .. controls +(-65:.19) and +(128:.18) .. (125:.43)
    arc[start angle=125,end angle=97,radius=.43]
    .. controls +(128:.18) and +(-65:.19) .. (neckB) -- cycle;
  \coordinate (frontB) at (117:.43);
  \coordinate (backB) at (105:.43);
  \draw (neckA) .. controls +( -65:.19) and +(128:.18) .. (125:.43);
  \draw (neckB) .. controls +( -65:.19) and +(128:.18) .. (97:.43);
\end{scope}

% Solid and dashed branches on the left
\draw (2.539,2.775)
  .. controls (3.34,3.18) and (4.25,3.24) .. (4.67,4.01)
  .. controls (4.91,4.45) and (4.87,4.70) .. (4.73,4.91)
  .. controls (4.56,5.19) and (5.02,4.94) .. (5.64,4.12)
  .. controls +(-65:.19) and +(128:.18) .. (frontB);
\draw[hiddenarc] (4.41,5.27)
  .. controls (4.93,5.30) and (5.34,4.72) .. (5.70,4.15)
  .. controls +(-65:.19) and +(128:.18) .. (backB);

% Gluing along the boundary of the four-dimensional disk.
\node at (9.99,3.04) {$\displaystyle\bigcup_{\partial D^4}$};

% The two copies of S^2 meet inside B'.
\begin{scope}[shift={(15.82,3.25)}]
  \draw (-3.23,0) -- (-.56,0) ( .56,0) -- (3.23,0);
  \draw (0,-3.20) -- (0,-.56) (0,.56) -- (0,3.72);
  \path[ballmark] (0,0) circle[radius=.56];
  \node at (-.76,-.80) {$B'$};
  \node at (1.2,3.45) {vertical $S^2$};
  \node at (3.3,-.3) {horizontal $S^2$};

  % Red additions inherit the line width and node font.
  \begin{scope}[red]
    % Two parallel lines at distance 0.102 from the axis of the tube.
    \pgfmathsetmacro{\gapY}{.102/cos(37)}
    \pgfmathsetmacro{\midY}{1.45*tan(37)}
    \pgfmathsetmacro{\turn}{asin(.102/.56)}
    \fill[red,opacity=.20] (-1.45,{\midY+\gapY})
      -- ({143-\turn}:.56)
      arc[start angle={143-\turn},end angle={143+\turn},radius=.56]
      -- (-1.45,{\midY-\gapY}) -- cycle;
    \draw (-1.45,3.72) -- (-1.45,{\midY+\gapY}) -- ({143-\turn}:.56);
    \draw (-1.45,-3.20) -- (-1.45,{\midY-\gapY}) -- ({143+\turn}:.56);
    \node[anchor=east] at (-1.62,3.45) {$S_1\#_{\gamma_{12}} S_2$};
  \end{scope}
  % Turn just beyond the opening in the red vertical line
  \coordinate (tip) at (-1.59,1.09);
  \draw (147:.56) -- (-1.45,1.043)
    .. controls (-1.51,1.088) and (-1.59,1.035) .. (tip);
  \draw[hiddenarc] (tip)
    .. controls (-1.59,1.15) and (-1.51,1.187) .. (-1.45,1.142)
    -- (139:.56);
\end{scope}
\end{tikzpicture}
\caption{}
\label{fig3}
\end{figure}

\section{Miscellaneous applications}\label{sec:app}

The goal of this section is to offer applications on embedded disks of Theorem \ref{thm1} and Theorem \ref{thm2}.
These results are stated in Theorem \ref{thm:app1} and Theorem \ref{thm:app2}.

\subsection{External stabilization distance for surfaces}

Let $X$ be an oriented, compact, connected $4$-manifold, possibly with boundary.
For non-negative integer $n$, we denote by $X_n = X \# n(S^2 \times S^2)$ 
the $n$-fold external stabilization of $X$.
Let $\Sigma_0$ and $\Sigma_1$ be two neatly embedded surfaces
in $X$ with $\partial \Sigma_0 = \partial \Sigma_1$.
Without loss of generality, we amy perform the connected sums away from
$\Sigma_0 \cup \Sigma_1$.
Following \cite{AKMR15}, we say that $\Sigma_0$ and
$\Sigma_1$ are \emph{$n$-stably isotopic} if they are smoothly
ambiently isotopic in $X_n$ relative to the boundary.

\begin{defn}
  The \emph{external stabilization distance} between
  $\Sigma_0$ and $\Sigma_1$ is defined by
  $$ d_{\rm ext}(\Sigma_0,\Sigma_1) = \min \{ n \in \ZZ_{\geq 0} |
  \Sigma_0 \text{ and } \Sigma_1 \text{ are } n\text{-stably isotopic} \}. $$
  If $\Sigma_0$ and $\Sigma_1$ are not $n$-stably isotopic
  for any non-negative integer $n$, we define
  $d_{\rm ext}(\Sigma_0,\Sigma_1) = \infty$.
\end{defn}

The following result is a restatement of Theorem \ref{thm:app1}.
We remark here that there is no difference when regarding an embedded $2$-disk as a map or a submanifold,
because the mapping class group of $D^2$ relative to the boundary is trivial.

\begin{thm}\label{thm:app1re}
  Let $D_0$ be a neatly embedded $2$-disk admitting a boundary geometric dual.
  For any $D_1$ in $\emb_\partial(D^2,X;D_0)$, it holds that
  $$ d_{\rm ext}(D_1,D_0) =
  \begin{cases}
  0, & \text{if } \ \Dax(D_1,D_0) = 0, \\
  1, & \text{if } \ \Dax(D_1,D_0) \neq 0
       \ \text{ and } \ \fq(D_1,D_0) = 0, \\
  \infty, & \text{if } \ \fq(D_1,D_0) \neq 0.
  \end{cases} $$
\end{thm}

\begin{proof}
  When $\Dax(D_1,D_0) = 0$, 
  it holds that $D_0,D_1$ are isotopic relative to the boundary, 
  according to \cite[Theorem 1.1]{KT24}.

  When $\Dax(D_1,D_0) \ne 0$, $D_0,D_1$ are no longer isotopic relative to the boundary in $X$.
  Under the assumption $\fq(D_1,D_0) = 0$,
  applying Theorem \ref{thm1}, we have
  $$ \Dax(j[D_1],j[D_0]) = \fq(D_1,D_0) = 0. $$
  Here $j[D_i]$ is the embedded disk in $X\# (S^2 \times S^2)$ corresponding to $D_i$ for $i=0,1$.
  Therefore, $D_0,D_1$ are $1$-stably isotopic.

  Now assume that $\fq(D_1,D_0) \neq 0$.
  We have $q(\Dax(D_1,D_0)) = \fq(D_1,D_0) \neq 0$ due to Theorem \ref{thm1}.
  It deduce that $\Dax(D_1,D_0) \neq 0$, hence $D_0,D_1$ are not isotopic relative to the boundary in $X$.
  For any positive integer $n$, applying Theorem \ref{thm1},
  we have $$\Dax(j^n[D_1],j^n[D_0]) = \fq(j^{n-1}[D_1],j^{n-1}[D_0]) = \fq(D_1,D_0) \neq 0,$$
  which indicate that $D_1,D_0$ are not $n$-stably isotopic.
  It concludes our proof.
\end{proof}

There is a direct corollary of Theorem \ref{thm:app1re} that one external stabilization is enough to resolve self-referential tubes.

\begin{cor}\label{cor:dext}
  Let $\Sigma_0$ be a neatly embedded compact surface in $X$ with a boundary geometric dual $G$.
  Suppose that $\Sigma_1$ is the embedded surface obtained by attaching self-referential tubes on $\Sigma_0$.
  Then it holds $d_{\rm ext}(\Sigma_0,\Sigma_1) \leq 1$.
\end{cor}

\begin{proof}
  We fix a relative handle decomposition of $\Sigma_0$, with exactly one $2$-handle $H_2$.
  Without loss of generality, we may assume that the bases of the self-referential tubes lie in the interior of $H_2$,
  and $G$ is also a boundary geometric dual of $H_2$.

  Let $X'$ be the $4$-manifold obtained by excluding a small open tubular neighbourhood of the $1$-handles of $\Sigma_0$.
  The portions of $\Sigma_0,\Sigma_1$ remaining in $X'$ are two neatly embedded disks $D_0,D_1$ with boundary geometric dual $G$.
  Note by the assumption that $D_1$ is obtained by attaching self-referential tubes on $D_0$.
  Therefore, according to \cite[Theorem 4.9]{G21} and \cite[Corollary 4.13]{KT24}, it holds
  $$ \Dax(D_1,D_0) = \left[\sum_{i} \epsilon_i(g_i + g_i^{-1})\right], \quad \fq(D_1,D_0) = q(\Dax(D_1,D_0)) = 0. $$
  Here $\epsilon_i \in \{\pm 1\}$ is a sign, $g_i$ is an nontrivial element in $\pi_1(X')$.
  Then we apply Theorem \ref{thm:app1re} to obtain $d_{\rm ext}(D_0,D_1) \leq 1$.
  It deduces that $d_{\rm ext}(\Sigma_0,\Sigma_1) \leq 1$.
\end{proof}

\begin{rem}
  Using the same argument in the proof of Corollary \ref{cor:dext}, it can be shown that 
  the homotopic but non-isotopic families constructed in \cite[Section 6]{LWXZ25} for $X = \Sigma_g \times S^2$, 
  and in \cite[Section 4]{Y26} for the nontrivial orientable $S^2$-bundle $X$ over $\Sigma_g$,
  become isotopic after one external stabilization.
  The only modification we have to take is first excluding a tubular neighbourhood of the interior geometric dual,
  to get families of embedded surfaces with boundary geometric dual in $4$-manifolds with boundary.
\end{rem}

\subsection{Equivalence of embedded disks}

Let $X$ be an oriented, compact, connected $4$-manifold with boundary,
and $D_0$ be a neatly embedded disk in $X$ admitting a boundary geometric dual.

In \cite[Proposition 1.7 and Figure 1]{KT24}, Kosanović and Teichner defined 
a geometric action $\phi$ of $\ZZ[\pi_1(X) \setminus \{1\}]^\sigma$ on $\emb_\partial(D^2,X;D_0)$,
via the finger moves and the Norman tricks.
We refer the readers to \cite[Figure 1]{KT24} for the detailed construction.
The following proposition shows the Dax invariant of the origional disk and the disk after action.

\begin{prop}\cite[Theorem 1.5]{KT24}\label{prop:kt3}
  For $\alpha \in \ZZ[\pi_1(X) \setminus \{1\}]^\sigma$, it holds that
  $$ \Dax(\phi(\alpha,D_0),D_0) = [\alpha] \in \frac{\ZZ[\pi_1(X) \setminus \{1\}]^\sigma}{d_3(\pi_3(X))}.$$
\end{prop}

Let $\alpha$ to be generated by elements of the form $g+g^{-1}$,
where $g$ is nontrivial in $\pi_1(X)$.
According to Proposition \ref{prop:kt3} and \cite[Theorem 1.1]{KT24}, 
the disk $\phi(\alpha,D_0)$ is isotopic to the disk obtained by attaching self-referential tubes on $D_0$,
because they have identical Dax invariant relative to $D_0$.
Therefore, as we reviewed in Example \ref{ex:srbbl}, 
there is a diffeomorphism $\psi:X \rightarrow X$ satisfying the following.
\begin{itemize}
  \item[(1)] $\psi$ fixes the boundary of $X$ pointwise.
  \item[(2)] $\psi(D_0)$ is isotopic to $\phi(\alpha,D_0)$ relative to the boundary.
  \item[(3)] $\psi$ is a composition of self-referential barbell diffeomorphisms.  
\end{itemize}

There is a natural question that, for an element $\tau$ in $T_X$,
whether there exist a diffeomorphism or composition of barbell maps, 
taking $D_0$ to the disk $\phi(t,D_0)$.
The following proposition due to Kosanović and Teichner partially answers the question.

\begin{prop}\cite[Remark 2.4]{KT24}\label{prop:kt4}
  For any $t$ in $\ZZ[\pi_1(X) \setminus \{1\}]^\sigma$,
  there is a diffeomorphism of $X$ relative to the boundary,
  taking $D_0$ to $\phi(t,D_0)$.
\end{prop}

\begin{proof}[Sketch of the proof]
  Let $D$ be a neatly embedded disk identical to $D_0$ in a small neighbourhood of the boundary.
  Then we may consider the relative Euler class $e_{D_0}(D) \in H^2(D^2,\partial D^2;\ZZ) \cong \ZZ$ of the bundle pair $(\nu D, \nu D_0|_{\partial D_0})$.
  Here $\nu D$ and $\nu D_0$ refer to the normal bundles of $D$ and $D_0$ respectively.
  
  In \cite[(2.2)]{KT24}, the space $\emb_\partial(D^2,X;D_0)^0$ is define to consist of the embedded disks $D$ satisfying $e_{D_0}(D) = 0$.
  Note that a regular homotopy does not change the relative Euler class.
  Therefore, it holds $$\emb_\partial(D^2,X;D_0) \subset \emb_\partial(D^2,X;D_0)^0.$$
  Since $t \in \ZZ[\pi_1(X) \setminus \{1\}]^\sigma$,
  we have $\phi(t,D_0) \in \emb_\partial(D^2,X;D_0)$.
  Then the result is directly deduced by \cite[Remark 2.4]{KT24}.
\end{proof}

Applying Theorem \ref{thm1} and Theorem \ref{thm2}, 
we can obstruct the diffeomorphism taking $D_0$ to $\phi(t,D_0)$ from being a composition of half-unknotted barbell diffeomorphisms,
under the assumption of Theorem \ref{thm:app2}.

\begin{proof}[Proof of Theorem \ref{thm:app2}]
  Assume that there is a self-diffeomorphism $\psi$ of $X$,
  satisfying the following conditions.
  \begin{itemize}
  \item[(1)] $\psi$ fixes the boundary of $X$ pointwise.
  \item[(2)] $\psi(D_0)$ is isotopic to $\phi(t,D_0)$ relative to the boundary. 
  Recall that $t$ is an element in $\ZZ[\pi_1(X)\setminus \{1\}]^\sigma$ 
  satisfying $\tilde{q}(t) \notin \mu_3(\pi_3(X))$ 
  \item[(3)] $\psi = \beta_1 \circ \cdots \circ \beta_n$, 
  where $n$ is a positive integer, and $\beta_1,\cdots,\beta_n$ are half-unknotted barbell diffeomorphisms.  
  \end{itemize}
  Without loss of generality, we amy perform the connected sum on $X$ away from $D_0$ and the support of $\psi$.
  According to Theorem \ref{thm2}, $\psi$ is isotopic to the identity in $X \# (S^2 \times S^2)$.
  However, we have
  \begin{align*}
    \Dax(j[\psi(D_0)],j[D_0]) &= q \circ \Dax(\psi(D_0),D_0) \\
    &= q \circ \Dax(\phi(t,D_0),D_0) \\
    &= q([t]) \\
    &= [\tilde{q}(t)] \ne 0 \in \frac{\ZZ_2[T_X]}{\mu_3(\pi_3(X))}.
  \end{align*}
  The first equation holds due to Theorem \ref{thm1}.
  The second equation holds because of the condition $(2)$.
  The third equation holds due to Proposition \ref{prop:kt3}.
  It indicate that $\psi(D_0)$ cannot be isotopic to $D_0$ relative to the boundary in $X \# (S^2 \times S^2)$. 
  Thus we obtain a contradiction.
\end{proof}

\bibliographystyle{plain}
\bibliography{daxinv}

\end{document}